\documentclass[leqno, 12pt]{article}
\usepackage{amsthm}
\usepackage{amssymb}
\usepackage{amsmath}
\usepackage[english]{babel}
\usepackage[utf8]{inputenc}
\usepackage[T1]{fontenc}
\usepackage[normalem]{ulem}
\usepackage{csquotes}
\usepackage{graphicx}
\usepackage{fullpage}
\usepackage{enumitem}
\usepackage{calc}
\usepackage{caption}
\usepackage{subcaption}
\usepackage{hyperref}
\usepackage[oldstyle]{libertine}
\usepackage{shuffle}
\usepackage{float}
\usepackage{marvosym}
\usepackage{xhfill}
\usepackage{tikz}
\usepackage{tikz-cd}
\usetikzlibrary{shapes,fit,positioning,calc,matrix,arrows}
\tikzset{
  optree/.style={scale=.5,thick,grow'=up,level distance=10mm,inner sep=1pt},
  comp/.style={draw=none,circle,fill,line width=0,inner sep=0pt},
  dot/.style={draw,circle,fill,inner sep=0pt,minimum width=3pt},
  circ/.style={draw,circle,inner sep=1pt,minimum width=4mm},
  emptycirc/.style={draw,circle,inner sep=1pt,minimum width=2mm},
  root/.style={level distance=10mm,inner sep=1pt},
  leaf/.style={draw=none,circle,fill,line width=0,inner sep=0pt},
  nodot/.style={draw,circle,inner sep=1pt},
}
\usepackage[
    backend=biber,
    style=numeric,
    natbib=true,
    url=false,
    doi=true,
    eprint=false
]{biblatex}
\newtheorem*{cnj*}{Conjecture}
\newtheorem{thmx}{Theorem}

\newtheorem{theorem}{Theorem}[section]
\newtheorem{corollary}[theorem]{Corollary}
\newtheorem{proposition}[theorem]{Proposition} 
\newtheorem{lemma}[theorem]{Lemma}
\newtheorem{conjecture}[theorem]{Conjecture}

\theoremstyle{definition}
\newtheorem{definition}[theorem]{Definition}

\theoremstyle{remark}
\newtheorem{remark}[theorem]{Remark}

\DeclareMathOperator{\Ob}{Ob}
\DeclareMathOperator{\Span}{Span}
\DeclareMathOperator{\Area}{Area}
\DeclareMathOperator{\Tort}{Tort}
\DeclareMathOperator{\Zinb}{Zinb}
\DeclareMathOperator{\Com}{Com}
\DeclareMathOperator{\Ima}{Im}

\DeclareMathOperator{\Mult}{Mult}

\newcommand{\id}{\mathrm{id}}
\newcommand{\gr}{\mathrm{gr}}
\newcommand{\kk}{\Bbbk}
\newcommand{\Sym}{\mathfrak{S}}
\newcommand{\br}[2]{\{#1,#2\}}
\newcommand{\hs}{\prec}

\title{Identities and left-normed commutators in half-shuffle algebras}
\date{}
\author{Paul Laubie}

\begin{document}

\maketitle

\begin{abstract}
	The recursive formula for the shuffle product, naturally defines a ``half-shuffle'' product.
	This half-shuffle product satisfies the Zinbiel identity; moreover, this identity generates all identities satisfied by the half-shuffle.
	By definition, the anti-commutator of the half-shuffle is the shuffle product, which is known to be both associative and commutative.
	A natural question is to complete this picture by finding a generating set for the identities satisfied by the commutator of the half-shuffle.
	This commutator is called the ``area bracket'' due to its interpretation within the theory of rough paths.
	It is anti-symmetric by definition, but it does not satisfy the Jacobi identity—or, in fact, any identity of arity 3.
	Dzhumadil'daev demonstrated that the area bracket satisfies a somewhat mysterious identity at arity 4: the Tortkara identity.
	First, we show that any iterated area bracket can be expressed as a linear combination of left-normed commutators.
	Next, we prove that the Tortkara identity generates all identities satisfied by the area bracket.
	In particular, this implies that free Tortkara algebras are special, and that the Tortkara operad embeds into the Zinbiel operad.
	The proof surprisingly relies on the spectral study of the top-to-random shuffle.
\end{abstract}

\section*{Introduction}

Let $X$ be an alphabet and $T(X)$ the space of non-empty words on $X$.
Splitting the shuffle product $u\shuffle v$ according to which of the two words provides the first letter gives the \emph{half-shuffle} $u\hs v$, with $u\shuffle v=u\hs v+v\hs u$.
We recall that a \emph{Zinbiel product} is a bilinear map satisfying $(u\hs v)\hs w=u\hs(v\hs w)+u\hs(w\hs v)$; the algebra $(T(X),\hs)$ is the free \emph{Zinbiel algebra} on $X$.

The commutator of the half-shuffle,
\[
	\br{u}{v}=u\hs v-v\hs u=2\,u\hs v-u\shuffle v,
\]
is the \emph{area bracket}.
Diehl, Lyons, Prei{\ss} and Reizenstein~\cite{DLPR20} showed that iterated areas generate the shuffle algebra, so that, up to polynomial operations, they carry all the information of the signature of rough paths; see also~\cite{SDLPR23,PThesis}.

The area bracket is anticommutative but satisfies neither the Jacobi identity nor any other identity in degree~$3$.
Dzhumadil'daev~\cite{Dzh05} showed that in degree $4$ it satisfies exactly one new identity, the \emph{Tortkara identity}
\[
\br{\br ab}{\br cd}+\br{\br ad}{\br cb}=\br{J(a,b,c)}{d}+\br{J(a,d,c)}{b},
\]
where $J(a,b,c)=\br{\br ab}c+\br{\br bc}a+\br{\br ca}b$.
Anticommutative algebras satisfying it are \emph{Tortkara algebras}.
Kolesnikov~\cite{K16} showed that not every Tortkara algebra embeds into a Zinbiel algebra, and Dzhumadil'daev, Ismailov and Mashurov~\cite{DzhIM19} described free special Tortkara algebras, in particular the image of the Tortkara operad in the Zinbiel operad.
The natural follow-up question is the description of the kernel of this map.

\begin{thmx}\label{thm:main}
	The Tortkara operad embeds into the Zinbiel operad.
\end{thmx}

This theorem answers the question of finding all the identities satisfied by the commutator of a Zinbiel product, first studied by Dzhumadil'daev in 2005 \cite{Dzh05}.
In particular:

\begin{thmx}
	Free Tortkara algebras are special.
\end{thmx}

The proof of Theorem~\ref{thm:main} starts by settling a conjecture on the area bracket.
Let $A(X)\subseteq T(X)$ be the subspace generated by $X$ under the area bracket.
We show that it admits an explicit basis consisting of left-normed brackets.
This answers a question raised in~\cite{PThesis}; the case of two letters was known, see~\cite{PThesis} and the references therein.

\begin{thmx}[Corollary~\ref{crl:basis}]\label{thm:A}
	Let $X$ be a totally ordered set.
	The letters of $X$ together with the left-normed brackets
	\[
		\br{\dots\br{a_1}{a_2}\dots}{a_k},\qquad k\geq 2,\ a_1,\dots,a_k\in X,\ a_{1}<a_2,
	\]
	form a basis of $A(X)$.
\end{thmx}

The proof of this theorem heavily relies on the relationship between the area bracket and the top-to-random shuffle, first discovered by Reizenstein \cite{RThesis}.
Indeed, for a letter $x$ and a word $w$,
\[
	\br{x}{w}=2\,xw-x\shuffle w=(2I-P)(xw),
\]
where $P$ is the linear map sending a word $a.w$ to $a\shuffle w$, that is, the unnormalised \emph{top-to-random shuffle}, whose spectral theory was computed by Diaconis, Fill and Pitman~\cite{DFP92}.
The above theorem then reduces to the injectivity of $2I-P$ on words whose second and third letters are antisymmetrised.

\begin{thmx}[Lemma~\ref{lem:key1}]\label{thm:B}
	Let $W^X$ be the span of the elements skew-symmetric in their second and third letters: 
	\[
		x_{\sigma(1)}x_{\sigma(2)}x_{\sigma(3)}\cdots x_{\sigma(n)}-x_{\sigma(1)}x_{\sigma(3)}x_{\sigma(2)}\cdots x_{\sigma(n)}
	\]
	Then $W^X$ contains no eigenvector of the top-to-random shuffle with eigenvalue $2$.
\end{thmx}

Theorem~\ref{thm:A} has a consequence for the Tortkara operad $\Tort$ itself.
Call a binary tree \emph{filiform} if each of its internal vertices has at most one child which is not a leaf.
Up to a sign, each filiform tree corresponds to a left-normed bracket in the free operad over one skew-symmetric generator.
In particular, there are $\frac{n!}{2}$ filiform shuffle trees with $n$ leaves, which is the dimension of the arity-$n$ component of the operad generated by the area bracket~\cite{DzhIM19}.
Since the left-normed brackets are linearly independent after evaluation in the Zinbiel operad, they are already linearly independent in $\Tort$.
Thus showing the embedding of $\Tort$ in $\Zinb$ reduces to showing that filiform trees form a basis of $\Tort$.

This is the classical strategy to show the embedding, using Gröbner bases to rewrite the left-hand side of the Tortkara relation to get only filiform trees.
However, this strategy is known to fail. 
Indeed, there is no monomial order on $\Tort$ such that the normal forms are the filiform trees.
In order to bypass this obstruction, let us choose another natural set of normal forms.
Call a binary shuffle tree \emph{max-root} if the parent of the maximal leaf is the root, and \emph{max-cherry} if the sibling of the maximal leaf is also a leaf.
The \emph{normalised max-root} and \emph{normalised max-cherry} trees are the max-root and max-cherry trees that are still normalised max-root or normalised max-cherry once we remove the maximal leaf. 
Note that a normalised max-root tree can become a normalised max-cherry tree (or the reverse) when removing the maximal leaf.
We say that a tree is \emph{nmrc} if it is either normalised max-root or normalised max-cherry.
A quick induction shows that for $n\geq3$, there are $\frac{(n-1)!}{2}$ normalised max-root trees, and $(n-1)\frac{(n-1)!}{2}$ normalised max-cherry trees.
The next idea is to rewrite everything with these new normal forms.

This strategy also fails: there is no monomial order on $\Tort$ such that the normal forms are the normalised max-cherry or max-root trees.
To apply the Gröbner basis strategy, we need a rewriting system with:
\begin{itemize}
	\item $\frac{n!}{2}$ normal forms;
	\item local confluence; and
	\item termination.
\end{itemize}
This is a bit too restrictive: we do not need ``termination'', we need to be able to avoid loops.
With sets, this is exactly ``termination'', but on vector spaces, the actual condition is ``$1$ is not an eigenvalue of the endomorphism associated to the rewriting system''.
However, checking that $1$ is not an eigenvalue is not easier for the nmrc trees than for the filiform trees, which brings us to the last key idea of the proof:
 the construction of a manageable endomorphism $Q$ by mixing filiform trees, and nmrc trees such that if $1$ is an eigenvalue for either filiform trees or nmrc trees, then it is also an eigenvalue for $Q$. 
This construction of the linear map $Q$ is the content of Lemma~\ref{lem:iso}.
To conclude the proof, we show injectivity of $Q-I$ via another lemma involving the top-to-random shuffle.

\begin{thmx}[Lemma~\ref{lem:key2}]\label{thm:C}
	Let $B_2^X$ be the span of the elements symmetric in their first and second letters: 
	\[
		x_{\sigma(1)}x_{\sigma(2)}\cdots x_{\sigma(n)}+x_{\sigma(2)}x_{\sigma(1)}\cdots x_{\sigma(n)}
	\]
	Then the intersection of $W^X$ with the image of $B_2^X$ under $P$ is trivial.
\end{thmx}

As a byproduct of the proof of Theorem~\ref{thm:main}, we get the following result:

\begin{thmx}
	Let $X=Y\sqcup\{\bullet\}$ be a set of cardinality at least $3$, and consider the maps $\phi_y$ defined as the substitution of $\{y,\bullet\}$ for $y$, and $\phi_\bullet$ as the bracketing by $\bullet$.
	Let us denote by $\Mult$ the multilinear part of an algebra.
	Then the map:
		\[
			\bigoplus_{x\in X}\phi_x:\bigoplus_{x\in X}\Mult(A(Y))\to \Mult(A(X))
		\]
	is an isomorphism.
\end{thmx}

\paragraph{Organisation of the article}
We begin with brief recollections on Zinbiel algebras, Tortkara algebras, and operads.
We then introduce and study the unnormalised top-to-random shuffle, showing the two key lemmas stated as Theorems~\ref{thm:B} and~\ref{thm:C} in the introduction.
In the third section we show Theorem~\ref{thm:A}.
In the following section, we introduce the filiform, max-root, and max-cherry shuffle trees, and prove the main result of the article, Theorem~\ref{thm:main}.
Finally, we discuss the freeness properties of the Zinbiel operad over the Tortkara operad.

\subsection*{Conventions}
	We work over a field $\kk$ of characteristic zero.
	For a finite set $X$, we write $V^X$ for the span of the words in which each letter of $X$ appears exactly once; if $|X|=n$, then $\dim V^X=n!$.
	For a letter $a$ and a word $w$, $a.w$ denotes their concatenation, and this notation is extended linearly in $w$.
	Every element $v\in V^X$ can be written uniquely as $v=\sum_{a\in X}a.v_a$ with $v_a\in V^{X\setminus\{a\}}$; we refer to this as the \emph{first-letter decomposition} of $v$.
	We denote by $T(X)=\Span(X\sqcup X^2\sqcup\dots)$ the reduced tensor algebra over $X$.

\section{Recollections}\label{sec:recollections}

\subsection{Shuffles, half-shuffles and Zinbiel algebras}

The shuffle product on $T(X)\oplus\kk$ is defined recursively by $u\shuffle\emptyset=\emptyset\shuffle u=u$ and
\[
a.u\shuffle b.v=a.(u\shuffle b.v)+b.(a.u\shuffle v),
\]
for letters $a,b$ and words $u,v$.
It is commutative and associative.
The \emph{(left) half-shuffle} is defined on non-empty words by
\[
a.u\hs v=a.(u\shuffle v),
\]
so that $u\shuffle v=u\hs v+v\hs u$.
It satisfies
\[
(x\hs y)\hs z=x\hs(y\hs z)+x\hs(z\hs y),
\]
the defining identity of (right) \emph{Zinbiel algebras}~\cite{L95}, and $(T(X),\hs)$ is the free Zinbiel algebra on $X$~\cite{L95,Sch58}.
In particular, the arity-$n$ component of the Zinbiel operad $\Zinb$ is the regular representation, $\Zinb(n)\cong V^{\{x_1,\dots,x_n\}}$, where $\Sym_n$ acts by relabelling the letters.

\begin{remark}
	Several works, for instance~\cite{DLPR20} and~\cite{DzhIM19}, use the right half-shuffle, in which the last letter is taken from the second argument.
	The reversal of words exchanges the two conventions.
	Thus, any result on left half-shuffles holds for right half-shuffles up to exchanging left and right.
\end{remark}

\subsection{The area bracket and Tortkara algebras}

The \emph{area bracket} is the commutator of the half-shuffle:
\[
\br{u}{v}=u\hs v-v\hs u=2\,u\hs v-u\shuffle v.
\]
When $x$ is a letter, $x\hs w=x.w$, hence
\begin{equation}\label{eq:bracketletter}
	\br{x}{w}=2\,x.w-x\shuffle w.
\end{equation}

\begin{definition}
	Let $A(X)\subseteq T(X)$ be the smallest subspace containing $X$ and stable under the area bracket.
	Its elements are called \emph{iterated areas}.
\end{definition}

The area bracket is anticommutative.
Dzhumadil'daev~\cite{Dzh05} proved that the commutator of any Zinbiel algebra satisfies the Tortkara identity
\[
\br{\br ab}{\br cd}+\br{\br ad}{\br cb}=\br{J(a,b,c)}{d}+\br{J(a,d,c)}{b},
\]
where $J(a,b,c)=\br{\br ab}c+\br{\br bc}a+\br{\br ca}b$, and that the commutator satisfies no identity of degree $3$ and no identity of degree $4$ that is not a consequence of this one.
An anticommutative algebra satisfying this identity is a \emph{Tortkara algebra}.
A Tortkara algebra is \emph{special} if it embeds into a Zinbiel algebra with its commutator, and an identity satisfied by all special Tortkara algebras but not by all Tortkara algebras is a \emph{special identity}.
Kolesnikov~\cite{K16} constructed Tortkara algebras that are not special.
We shall show that there are no special identities in characteristic $0$.

\subsection{Operads}

We refer to~\cite{LV12} for symmetric operads and to~\cite{DKh10} for shuffle operads.
Let $\mu$ be an anticommutative binary operation and $\mathcal{T}(\mu)$ the free operad it generates.
The \emph{Tortkara operad} is $\Tort=\mathcal{T}(\mu)/(t)$, where $t\in\mathcal{T}(\mu)(4)$ is the Tortkara identity.
Let $\Area\subseteq\Zinb$ be the suboperad generated by the area bracket.
By the result of Dzhumadil'daev recalled above, there is a surjective morphism of operads
\[
\Theta\colon\Tort\twoheadrightarrow\Area,\qquad \mu\mapsto\br{-}{-},
\]
whose kernel consists of the special identities.
Thus showing that there are no special identities is equivalent to showing that $\Tort\simeq\Area$.
Dzhumadil'daev, Ismailov and Mashurov~\cite{DzhIM19} described the free special Tortkara algebras; in particular, $\dim\Area(n)=n!/2$ for $n\geq2$.

By forgetting the symmetric group actions, a symmetric operad defines a shuffle operad with the same underlying spaces~\cite{DKh10}.
A basis of $\mathcal{T}(\mu)(n)$ is given by \emph{shuffle trees}: planar binary trees whose leaves are labelled by $1,\dots,n$ such that, at each internal vertex, the smallest label of the left subtree is smaller than the smallest label of the right subtree.
There are $(2n-3)!!$ of them.

\section{The unnormalised top-to-random shuffle}\label{sec:t2r}

The top-to-random shuffle is a classical operator.
Its transpose, often referred to as the Tsetlin library or the move-to-front scheme, goes back to Tsetlin~\cite{Ts63}.
It also appears in algebraic contexts, for example in~\cite{GR89}.
The spectrum and the spectral projectors of the top-to-random shuffle were computed in~\cite{DFP92}; for completeness, we give a short proof of these results.

\begin{definition}
	Let $X=\{x_1,\dots,x_n\}$ be a finite set with $n$ elements.
	The \emph{unnormalised top-to-random shuffle} is the linear map
	\[
		P\colon V^X\to V^X,\qquad a.w\mapsto a\shuffle w.
	\]
	More generally, for $0\leq k\leq n$, the \emph{unnormalised $k$-top-to-random shuffle} is the linear map
	\[
		P_k\colon V^X\to V^X,\qquad a_1\cdots a_k.w\mapsto a_1\shuffle\cdots\shuffle a_k\shuffle w.
	\]
\end{definition}

For example, we have $P_0=I$, $P_1=P$ and $P_{n-1}=P_n$.

\begin{lemma}\label{lem:rec}
	For $0\leq k\leq n-1$, we have $P\circ P_k=P_{k+1}+k\,P_k$.
\end{lemma}

\begin{proof}
	Let $u=a_1\cdots a_k.w$ with $w=b_1\cdots b_m$ and $m=n-k\geq1$.
	Then $P(P_k(u))=\sum_v P(v)$, where $v$ runs over the words in which the letters of $w$ appear in order.
	We sort these words according to their first letter.

	If $v$ starts with $b_1$, then $P(v)$ is the sum of the words obtained by inserting $b_1$ anywhere in the word $v'$ obtained by removing $b_1$ from $v$.
	The pairs $(v',j)$ with $j$ the insertion position of $b_1$ are in bijection with the words in which $b_2,\dots,b_m$ appear in order, so these terms contribute $P_{k+1}(u)$.

	If $v$ starts with $a_i$, then $P(v)$ is the sum of the words obtained by inserting $a_i$ anywhere in the word obtained by removing $a_i$ from $v$.
	For fixed $i$, the pairs $(v',j)$ with $j$ the insertion position of $a_i$ are in bijection with the words in which the letters of $w$ appear in order, so these terms contribute $P_k(u)$ for each $i\in\{1,\dots,k\}$.
\end{proof}

\begin{theorem}[{\cite{DFP92}}]\label{thm:orth}
	The map $P$ is diagonalisable and its eigenvalues belong to $\{0,1,\dots,n-2,n\}$.
	For $k\geq0$, let $V^X_k$ be the eigenspace associated with the eigenvalue $k$ (possibly the zero space) and $E_k$ the projection onto $V^X_k$ along the other eigenspaces. Then
	\[
		P_k=P(P-I)\cdots(P-(k-1)I)\qquad\text{and}\qquad E_k=\sum_{j=k}^{n}(-1)^{j-k}\frac{1}{k!\,(j-k)!}P_j.
	\]
\end{theorem}

\begin{proof}
	From Lemma~\ref{lem:rec}, an induction on $k$ gives:
	\[
		P_k=P(P-I)\cdots(P-(k-1)I)
	\]
	Since $P_n=P_{n-1}$, we get $P(P-I)\cdots(P-(n-2)I)(P-nI)=P_n-P_{n-1}=0$.
	This polynomial has simple roots $0,1,\dots,n-2,n$, hence $P$ is diagonalisable with eigenvalues $\{0,1,\dots,n-2,n\}$.
	For the projector formula, it suffices to evaluate the right-hand side on an eigenvector of eigenvalue $\lambda\in\{0,\dots,n\}$.
	Since $P_j$ acts by $\lambda(\lambda-1)\cdots(\lambda-j+1)$, the right-hand side acts by
	\[
		\sum_{j=k}^{n}(-1)^{j-k}\binom{\lambda}{k}\binom{\lambda-k}{j-k}=\binom{\lambda}{k}(1-1)^{\lambda-k}=\delta_{\lambda,k}
	\]
	when $\lambda\geq k$, and by $0$ when $\lambda<k$.
\end{proof}

We shall use the following consequence of Theorem~\ref{thm:orth}: $\Ima P=\bigoplus_{k\geq1}V^X_k$, so that, in particular, $\ker P\cap\Ima P=0$.
We shall also use the following identity, valid for letters $x,y$ and a word $w$:
\begin{equation}\label{eq:PminusI}
	(P-I)(x.y.w)=x\shuffle (y.w)-x.y.w=y.(x\shuffle w)=y.P(x.w).
\end{equation}

\begin{definition}
	Let $s:V^X\to V^X$ be the map exchanging the first two letters.
	Let $A_2^X\subseteq V^X$ be the span of the words antisymmetrised in their first two letters:
	\[
		A_2^X=\bigoplus_{\{a,b\}\subset X, a\neq b}(a.b-b.a).V^{X\setminus \{a,b\}}=\ker\left(\id+s\right)
	\]
	Let $W^X\subseteq V^X$ be the span of the words antisymmetrised in their second and third letters:
	\[
		W^X=\bigoplus_{a\in X}a.A_2^{X\setminus\{a\}}
	\]
	Let $B_2^X$ be the span of the words symmetrised in their first two letters:
	\[
		B_2^X=\bigoplus_{\{a,b\}\subseteq X, a\neq b}(a.b+b.a).V^{X\setminus \{a,b\}}=\ker\left(\id-s\right)
	\]
\end{definition}

Note that $\dim A_2^X=\dim W^X=n!/2$ for $n\geq2$ and $n\geq3$ respectively.

\begin{proposition}\label{prop:A2}
	We have $A_2^X\subseteq V^X_0\oplus V^X_1$.
	Moreover, for $v\in A_2^X$, we have $E_1(v)=P(v)$ and $E_0(v)=v-P(v)$.
\end{proposition}

\begin{proof}
	For $k\geq2$ and letters $a,b$, we have
	\[
		P_k(a.b.w-b.a.w)=(a\shuffle b-b\shuffle a)\shuffle P_{k-2}(w)=0,
	\]
	where $P_{k-2}$ acts on the letters of $w$, so that $P_k$ vanishes on $A_2^X$.
	By Theorem~\ref{thm:orth}, $E_k$ vanishes on $A_2^X$ for $k\geq2$.
	Hence $A_2^X\subseteq V_0^X\oplus V_1^X$, on which $P$ acts as the projection onto $V_1^X$ along $V_0^X$.
\end{proof}

\begin{lemma}\label{lem:key1}
	We have $W^X\cap V_2^X=0$.
\end{lemma}

\begin{proof}
	Let $u\in W^X\cap V_2^X$, and write
	\[
		u=\sum_{a}a.u_a,\qquad u_a=\sum_{b}b.v_{a,b},\qquad v_{a,b}=\sum_{c}c.w_{a,b,c},
	\]
	for the iterated first-letter decompositions, where $a,b,c$ run over pairwise distinct letters of $X$ and $w_{a,b,c}\in V^{X\setminus\{a,b,c\}}$.
	The condition $u\in W^X$ means that $u_a\in A_2^{X\setminus\{a\}}$ for all $a$, that is, $w_{a,b,c}=-w_{a,c,b}$.

	First, let us show that $u_a\in V_1^{X\setminus\{a\}}$ for all $a$.
	By~\eqref{eq:PminusI},
	\[
		(P-I)(u)=\sum_{a,b}(P-I)(b.a.v_{b,a})=\sum_{a}a.P\Big(\sum_{b}b.v_{b,a}\Big).
	\]
	Since $(P-I)(u)=u$, comparing the first-letter decompositions gives
	\begin{equation}\label{eq:K1im}
		u_a=P\Big(\sum_{b}b.v_{b,a}\Big)=\sum_b b\shuffle v_{b,a}.
	\end{equation}
	Hence $u_a\in\Ima P$.
	By Proposition~\ref{prop:A2}, $u_a\in V_0^{X\setminus\{a\}}\oplus V_1^{X\setminus\{a\}}$, and since $\Ima P=\bigoplus_{k\geq1}V_k$, we get $u_a\in V_1^{X\setminus\{a\}}$.

	Now, let us show that $v_{a,c}\in \ker P$ for all $a,c$.
	Since $P(u_a)=u_a$, we get by~\eqref{eq:PminusI}
	\[
		0=(P-I)(u_a)=\sum_{b,c}(P-I)(b.c.w_{a,b,c})=\sum_c c.P\Big(\sum_b b.w_{a,b,c}\Big),
	\]
	hence $P\big(\sum_b b.w_{a,b,c}\big)=0$ for all $c$.
	By antisymmetry, $\sum_b b.w_{a,b,c}=-\sum_b b.w_{a,c,b}=-v_{a,c}$, so that $v_{a,c}\in\ker P$.

	Let us show that $v_{a,c}=v_{c,a}$ for all $a,c$.
	By~\eqref{eq:K1im}, we have:
	\[
		\sum_c c.v_{a,c}=u_a=\sum_{b,d} P(b.d.w_{b,a,d})=\sum_{b,d}\left(b.d.w_{b,a,d}+d.(b\shuffle w_{b,a,d})\right).
	\]
	Taking the component with first letter $c$, we get
	\[
		v_{a,c}=v_{c,a}+P\Big(\sum_{b}b.w_{b,a,c}\Big).
	\]
	Since $v_{a,c}-v_{c,a}$ belongs to both $\ker P$ and $\Ima P$, and $\ker P\cap\Ima P=0$, we obtain $v_{a,c}=v_{c,a}$.

	Chaining the previous equalities, we get
	\[
		w_{a,b,c}=w_{b,a,c}=-w_{b,c,a}=-w_{c,b,a}=w_{c,a,b}=w_{a,c,b}=-w_{a,b,c},
	\]
	so $w_{a,b,c}=0$ for all $a,b,c$, and $u=0$.
\end{proof}

\begin{lemma}\label{lem:key2}
	We have $W^X\cap P(B_2^X)=0$.	
\end{lemma}

\begin{proof}
	Let $u\in W^X\cap P(B_2^X)$, and write
	\[
		u=\sum_{a}a.u_a,\qquad u_a=\sum_{b}b.v_{a,b},\qquad v_{a,b}=\sum_{c}c.w_{a,b,c},
	\]
	for the iterated first-letter decompositions, where $a,b,c$ run over pairwise distinct letters of $X$ and $w_{a,b,c}\in V^{X\setminus\{a,b,c\}}$.
	The condition $u\in W^X$ means that $u_a\in A_2^{X\setminus\{a\}}$ for all $a$, that is, $w_{a,b,c}=-w_{a,c,b}$.

	First, since $u\in P(B_2^X)$, there exists $\omega=\sum_{a,b}a.b.\omega_{a,b}\in B_2^X$ such that $u=P(\omega)$.
	The condition $\omega \in B_2^X$ means that $\omega_{a,b}=\omega_{b,a}$.
	Let us write $u_a$ in terms of $\omega_{a,b}$:
	\[
		\sum_a a.u_a=\sum_{a,b} a.b.\omega_{a,b} + \sum_{a,b} b.(a\shuffle\omega_{a,b})
	\]
	Taking the component with first letter $a$, we get:
	\[
		u_a= \sum_{a,b} b.\omega_{a,b} + (b\shuffle\omega_{b,a})=(P+I)\left(\sum_b b.\omega_{a,b}\right)
	\]
	
	Let us invert $(P+I)$. 
	Since $u_a\in A_2^{X\setminus\{a\}}$, we have $P(u_a)\in V_1^{X\setminus\{a\}}$, and $(I-P)(u_a)\in V_0^{X\setminus\{a\}}$.
	Thus $2u_a=(P+I)(2u_a - P(u_a))$, and by injectivity of $(P+I)$, we have:
	\[
		2\sum_b b.\omega_{a,b} = 2u_a - P(u_a)
	\]
	Taking the component with first letter $b$, we get:
	\[
		2\omega_{a,b} = v_{a,b} - \sum_c c\shuffle w_{a,c,b} = (P+I)(v_{a,b}) 
	\]
	Thus, $v_{a,b}=(P+I)^{-1}(2\omega_{a,b})=(P+I)^{-1}(2\omega_{b,a})=v_{b,a}$.

	Chaining the previous equalities, we get
	\[
		w_{a,b,c}=w_{b,a,c}=-w_{b,c,a}=-w_{c,b,a}=w_{c,a,b}=w_{a,c,b}=-w_{a,b,c},
	\]
	so $w_{a,b,c}=0$ for all $a,b,c$, and $u=0$.	
\end{proof}

\section{Left-normed basis for iterated areas}\label{sec:area}

Consider the linear map
\[
	\varphi\colon T(X)\to T(X),\qquad x.w\mapsto 2\,x.w-x\shuffle w,
\]
for $x$ a letter and $w$ a word.
By~\eqref{eq:bracketletter}, $\varphi(x.w)=\br{x}{w}$, and on $V^X$ we have $\varphi=2I-P$.
Lemma~\ref{lem:key1} therefore states that $\varphi$ is injective on $W^X$.

\begin{lemma}\label{lem:inclusion}
	Let $A_2(X)=\Span(X)\oplus\Span\big((a_1a_2-a_2a_1)w\mid a_1,a_2\in X,\ w\text{ a word}\big)$.
	Then $A(X)\subseteq A_2(X)$.
\end{lemma}

\begin{proof}
	Since $X\subseteq A_2(X)$, it suffices to show that $A_2(X)$ is stable under the area bracket.
	By bilinearity and anticommutativity, it suffices to check that $\br uv\in A_2(X)$ in the following three cases.
	\begin{itemize}
		\item If $u,v\in X$, then $\br uv=uv-vu\in A_2(X)$.
		\item If $u\in X$ and $v=(a_1a_2-a_2a_1)w$, then
			\[
				\br{u}{v}=-(a_1u-ua_1)a_2w+(a_2u-ua_2)a_1w-(a_1a_2-a_2a_1)(u\shuffle w)\in A_2(X).
			\]
		\item If $u=(b_1b_2-b_2b_1)\omega$ and $v=(a_1a_2-a_2a_1)w$, then
			\begin{align*}
				\br{u}{v}= {} & (b_1b_2-b_2b_1)(v\shuffle\omega)-(a_1a_2-a_2a_1)(u\shuffle w)\\
				& +(b_1a_1-a_1b_1)(b_2\omega\shuffle a_2w)-(b_2a_1-a_1b_2)(b_1\omega\shuffle a_2w)\\
				& -(b_1a_2-a_2b_1)(b_2\omega\shuffle a_1w)+(b_2a_2-a_2b_2)(b_1\omega\shuffle a_1w),
			\end{align*}
		which belongs to $A_2(X)$. \qedhere
	\end{itemize}
\end{proof}

This lemma is one half of the characterisation of iterated areas due to Dzhumadil'daev, Ismailov and Mashurov~\cite{DzhIM19}, who show that the above inclusion is in fact an equality.
We nevertheless include a proof, since the main theorem of this section gives an alternative proof of this characterisation (Corollary~\ref{crl:basis}).

\begin{definition}
	The \emph{left-normed bracket} on $a_1,\dots,a_k\in X$ is the iterated area
	\[
		c(a_1,\dots,a_k)=\br{\cdots\br{a_1}{a_2}\cdots}{a_k},\qquad a_1<a_2
	\]
	Let $\psi_X\colon A_2^X\to V^X$ be the linear map defined by
	\[
		\psi_X\big((a_1a_2-a_2a_1)a_3\cdots a_n\big)=(-1)^nc(a_1,\dots,a_n).
	\]
\end{definition}

The map $\psi_X$ is well defined since $c(a_1,\dots,a_k)$ is skew-symmetric in $(a_1,a_2)$.
By Lemma~\ref{lem:inclusion}, its image is contained in $A_2^X$.

\begin{theorem}\label{thm:psi}
	For any finite set $X$ with at least two elements, the map $\psi_X\colon A_2^X\to A_2^X$ is bijective.
\end{theorem}

\begin{proof}
	We proceed by induction on $|X|$.
	If $|X|=2$, then $A_2^X$ is spanned by $x_1x_2-x_2x_1=\br{x_1}{x_2}$, and $\psi_X$ is the identity.
	Assume $n\geq 2$ and that the theorem holds for any set of $n$ elements. 
	Let us show it holds for $|X|=n+1$.
	Since $-c(a_1,\dots,a_n,a)=\br{a}{c(a_1,\dots,a_n)}=\varphi\big(a.c(a_1,\dots,a_n)\big)$, the map $\psi_X$ factors as
\[\begin{tikzcd}
	{A_2^X} & {\bigoplus_{a\in X}a.A_2^{X\setminus\{a\}}} && {\bigoplus_{a\in X}a.A_2^{X\setminus\{a\}}} = {W^X} & {A_2^X}
	\arrow["{\sim}", from=1-1, to=1-2]
        \arrow["{\bigoplus_{a}\id\otimes\psi_{X\setminus\{a\}}}", from=1-2, to=1-4]
        \arrow["\varphi", from=1-4, to=1-5]
\end{tikzcd}\]
	The first isomorphism is the shift moving the last letter to the front.
	The middle map is bijective by the induction hypothesis, and $\varphi$ is injective on $W^X$ by Lemma~\ref{lem:key1}.
	Thus $\psi_X$ is injective, so it is bijective.
\end{proof}

\begin{corollary}\label{crl:basis}
	The letters together with the left-normed brackets form a basis of $A_2(X)$; in particular $A(X)=A_2(X)$.
\end{corollary}

\begin{proof}
	It suffices to treat the homogeneous components.
	Let $\lambda=(\lambda_1,\dots,\lambda_n)\in\mathbb{N}^n$, and consider the component of weight $\lambda$ of $T(X)$, that is, the component in which each $x_i$ appears $\lambda_i$ times.
	Let $Y=\{y_{i,j}\mid 1\leq i\leq n, 1\leq j\leq \lambda_i\}$.
	The result holds on $V^Y$ by Theorem~\ref{thm:psi}, and the map $y_{i,j}\mapsto x_i$ transfers it to the component of weight $\lambda$.

	Since left-normed brackets are iterated areas, we get $A(X)=A_2(X)$.
\end{proof}

We recover the characterisation of \cite{DzhIM19}.

\section{Embedding of the Tortkara operad}\label{sec:operad}

We recall that a basis of $\mathcal{T}(\mu)$, the free operad generated by $\mu$, is given by the shuffle trees.

\begin{definition}
	\begin{itemize}
		\item A shuffle tree is \emph{filiform} if at most one child of each internal vertex is an internal vertex.
			We denote by $F(n)$ the set of filiform trees with $n$ leaves.
		\item A shuffle tree is \emph{max-root} if the maximal leaf is connected to the root. 
			We denote by $R(n)$ the set of max-root trees with $n$ leaves.
		\item A shuffle tree is \emph{max-cherry} if the sibling of the maximal leaf is also a leaf.
			We denote by $C(n)$ the set of max-cherry trees with $n$ leaves.
	\end{itemize}
	Let us recursively define $\bar{R}(n)$ and $\bar{C}(n)$ by $\bar{R}(2)=\emptyset$, $\bar{C}(2)=\{(1,2)\}$, and:
	\[
		\bar{R}(n+1)=(*,n+1)\circ_{*}\left(\bar{R}(n)\sqcup \bar{C}(n)\right) \qquad \bar{C}(n+1)=\bigsqcup_{k=1}^n\left(\bar{R}(n)\sqcup \bar{C}(n)\right)\circ_k(k,n+1)
	\]
	We denote by $\mathcal{F},\mathcal{R},\mathcal{C},\bar{\mathcal{R}},\bar{\mathcal{C}}$ their respective spans.
\end{definition}

\begin{proposition}
	For $n\geq 3$, we have $|\bar{R}(n)|=\frac{(n-1)!}{2}$ and $|\bar{C}(n)|=(n-1)\frac{(n-1)!}{2}$.
\end{proposition}

\begin{proof}
	By construction, we have $|\bar{R}(n+1)|=|\bar{R}(n)|+|\bar{C}(n)|$, and $|\bar{C}(n+1)|=n\left(|\bar{R}(n)|+|\bar{C}(n)|\right)$ for $n\geq 2$.
	For $n=3$, we get $|\bar{R}(3)|=1$ and $|\bar{C}(3)|=2$.
	By induction, we have $|\bar{R}(n)|=\frac{(n-1)!}{2}$ and $|\bar{C}(n)|=(n-1)\frac{(n-1)!}{2}$.
\end{proof}

\begin{definition}
	We define the \emph{obstruction space} of the Tortkara operad $\Tort$ as:
	\[
		\Ob(n)=\Tort(n)/\left(\mathcal{R}(n)+ \mathcal{C}(n)\right)
	\]
\end{definition}

\begin{lemma}\label{lem:iso}
	Let $n\geq 3$ be such that $\Ob(k)=0$ for $3\leq k\leq n$.
	Then, for $k\leq n$, we have 
		$$\mathcal{F}(k)\simeq\Area(k)\simeq\Tort(k)\simeq\bar{\mathcal{R}}(k)\oplus\bar{\mathcal{C}}(k)$$ 
	In this case, we denote:
	\begin{itemize}
		\item by $\pi_R$ the projector onto $\bar{\mathcal{R}}(k)$ parallel to $\bar{\mathcal{C}}(k)$, and $\pi_C=\id-\pi_R$ the projector onto $\bar{\mathcal{C}}(k)$;
		\item by $f$ the isomorphism $\Tort(k-1)\to\bar{\mathcal{R}}(k)$ given by $\tau\mapsto (*,k)\circ_*\tau$;
		\item by $Q:\mathcal{F}(k-1)\to \mathcal{F}(k-1)$ given by 
			\begin{align*}
				(L,\ell)  \mapsto & f^{-1}\left(\pi_R\left(((L,k),\ell)\right)\right)\\
				(1,L)  \mapsto & f^{-1}\left(\pi_R\left((1,(L,k))\right)\right)
			\end{align*}
	\end{itemize}
\end{lemma}

\begin{proof}
	The first isomorphism is a direct consequence of Corollary~\ref{crl:basis} since any filiform tree is equal to a left-normed bracket up to a sign.

	We have a canonical map:
		\[
			\bar{\mathcal{R}}(k)\oplus\bar{\mathcal{C}}(k)\to \Tort(k)
		\]
	given by the projection of the free operad onto $\Tort$; let us show that it is surjective by induction on the arity.
	This is clear in arity $2$. 
	Assume this holds in arity $k<n$.
	Since $\Ob(k+1)=0$, any $\tau\in \Tort(k+1)$ is a linear combination of elements of $R(k+1)$ and $C(k+1)$.
	Thus
		\[
			\tau=\lambda_0(\tau_0,k+1)+\sum_{i=1}^k\lambda_i \tau_i\circ_i(i,k+1)
		\]
	By the induction hypothesis, each $\tau_i$ belongs to the image of $\bar{\mathcal{R}}(k)\oplus\bar{\mathcal{C}}(k)$; thus, $\tau$ is in the image of $\bar{\mathcal{R}}(k+1)\oplus\bar{\mathcal{C}}(k+1)$.
	Thus the composition:
		\[
			\bar{\mathcal{R}}\oplus\bar{\mathcal{C}}\to \Tort(k)\to \Area(k)
		\]
	is surjective. 
	By equality of dimensions, both maps are bijective.
\end{proof}

\begin{lemma}\label{lem:inj}
	Let $n\geq 3$ be such that $\Ob(k)=0$ for $3\leq k\leq n$.
	If $(I-Q):\mathcal{F}(k-1)\to \mathcal{F}(k-1)$ is injective for $3\leq k\leq n$, then $\Ob(n+1)=0$.
\end{lemma}

\begin{proof}
	To simplify notation, let us work in the multilinear part of the free Tortkara algebra of a totally ordered set $X$.
	We denote by $\bullet$ the maximal element of $X=Y\sqcup\{\bullet\}$.
	Let $T=\br MR$ be of arity $n+1$; let us show that $T\sim 0$ in $\Ob(n+1)$.
	We may assume that $M$ and $R$ have disjoint sets of generators, denoted $X_M$ and $X_R$, and $\bullet\in X_M=Y_M\sqcup\{\bullet\}$.
	We proceed by induction on the arity of $M$. If $M$ has arity $1$ or $2$, then $T\sim 0$ since it is respectively max-root or max-cherry.

	Since $M$ has arity at most $n$, we have $M=\lambda\br{N}{\bullet}+H$, with $H$ a linear combination of max-cherry trees.
	We have $\br HR\sim 0$ in $\Ob$; thus $T\sim \lambda \br{\br{N}{\bullet}}{R}$.
	Moreover, since $N$ has arity at most $n-1$, it is an iterated area, and $N=\sum_{x\in Y_M}\lambda_x\br{L_x}{x}$.
	Thus, it suffices to treat the case $\br{\br{\br Lx}{\bullet}}{R}$.
	We have
	\begin{align*}
		\br{\br{\br Lx}{\bullet}}{R} & = \br{\br{\br L\bullet}{x}}{R} + \br{\br{L}{\br x\bullet}}{R}\\
		& \phantom{=} + \br{\br{\br LR}{x}}{\bullet} - \br{\br{\br Lx}{R}}{\bullet} - \br{\br{L}{\br Rx}}{\bullet}\\
		& \phantom{=} - \br{\br LR}{\br x\bullet} + \br{\br L\bullet}{\br Rx}\\
		& \sim \br{\br{\br L\bullet}{x}}{R}\\
		& \sim \br{\pi_R(\br{\br L\bullet}{x})}{R} + \br{\pi_C(\br{\br L\bullet}{x})}{R}\\
		& \sim \br{\pi_R(\br{\br L\bullet}{x})}{R}
	\end{align*}
	Indeed, for the first equality, each term of the right-hand side is a max-root or a max-cherry tree except the first and the last, and the last vanishes by the induction hypothesis. 
	Since $\pi_R(\br {\br L\bullet}{x})=\br{Q(\br Lx)}{\bullet}$, we have
	\[
		\br{\br{(I-Q)(\br Lx)}{\bullet}}{R} \sim 0
	\]
	If $(I-Q)$ is injective, by equality of dimensions it is bijective, and we get $\br{\br{\br Lx}{\bullet}}{R}\sim 0$ in $\Ob(n+1)$.
\end{proof}

\begin{theorem}
	The operad $\Tort$ embeds into $\Zinb$.
\end{theorem}

\begin{proof}
	It is clear that $\Ob(3)=0$.
	Let $n\geq 3$ and assume that $\Ob(k)=0$ for $3\leq k\leq n$.
	By the previous lemma, it is enough to show that $(I-Q):\mathcal{F}(k-1)\to \mathcal{F}(k-1)$ is injective.

	To simplify notation, let us work in the multilinear part of the free Tortkara algebra of a totally ordered set $X$ with $k$ elements.
	By Lemma~\ref{lem:iso}, this is isomorphic to the multilinear part of iterated areas.
	We denote by $\bullet$ the maximal element of $X=Y\sqcup\{\bullet\}$.
	Let $J_R:A(Y)\to A(X)$ be defined by $\br ux\mapsto \br{\br ux}{\bullet} - \br{\br u\bullet}{x}$.
	The map is well defined since left-normed brackets form a basis of the iterated areas.
	\begin{align*}
		J_R(\br ux) & = \br{\br ux}{\bullet} - \br{\br u\bullet}{x}\\
		& = \bullet\shuffle x\shuffle u - 2 \bullet\shuffle(x.u) - 2 \bullet.(x\shuffle u) + 4\bullet.x.u\\
		& \phantom{=} -  x\shuffle \bullet\shuffle u + 2 x\shuffle(\bullet.u) + 2 x.(\bullet\shuffle u) - 4x.\bullet.u\\
		& = \bullet\shuffle x\shuffle u - 2 \bullet.x.u - 2x.(\bullet\shuffle u) - 2 \bullet.(x\shuffle u) + 4\bullet.x.u\\
		& \phantom{=} -  x\shuffle \bullet\shuffle u + 2 x.\bullet.u + 2 \bullet.(x\shuffle u) + 2 x.(\bullet\shuffle u) - 4x.\bullet.u\\
		& = 2 (\bullet.x - x.\bullet).u
	\end{align*}
	Thus $\Ima J_R =\{\bullet.w-s(\bullet.w) \mid w\in W^Y\}$.
	Let $C^X$ be the span of the max-cherry trees in $A(X)$, and let us show that $\Ima J_R\cap C^X=0$.
	For $x\in Y$ and $u=v.x.w\in V^Y$, we define $u\circ_x \br x\bullet $ by
	\begin{equation}\label{eq:comp}
		u\circ_x \br x\bullet = v.x.(\bullet\shuffle w) - v.\bullet.(x\shuffle w)
	\end{equation}
	This is exactly the composition of $u$ with $\br x\bullet$ in $x$; indeed, if 
		\[
			u=a_1\dots a_{k-2}=a_1\hs (\dots\hs (a_{k-3}\hs a_{k-2})\dots)
		\]
		then
		\[
			u\circ_x \br x\bullet=a_1\hs (\dots \hs (\br x\bullet \hs (\dots \hs (a_{k-3}\hs a_{k-2})\dots))\dots)
		\]

	Let $v\in\Ima J_R \cap C^X$.
	Then $v=\sum_{x\in Y}u^x\circ_x \br x\bullet$ with each $u^x\in A(Y)$. 
	Let $u^x_i$ be the component of $u^x$ with $x$ in the $i$-th position, and $w^i=\sum_{x\in Y}u^x_i$, with the convention $w^k=0$.
	Since $u^x\in A_2^Y$, we have $s(u^x_1)=-u^x_2$; thus $s(w^1)=-w^2$.
	Let us compute $v_\bullet$, the component of $v$ whose first letter is $\bullet$. 
	We know that $v=\bullet.v_\bullet - s(\bullet.v_\bullet)$, and that $v_\bullet\in W^Y$.
	By projection on the component of $v$ whose first letter is $\bullet$, we have $v_\bullet=-P(w^1)$.

	To apply Lemma~\ref{lem:key2}, we need to show that $w^1=-w^2$.
	Let $P^{(i)}=I_{i-1}\otimes P$; this is the shuffle of the $i$-th letter into the $k-i$ last letters (here the words are over $Y$ and have $k-1$ letters).
	For example, we have $P^{(1)}=P$, $P^{(2)}=(P-I)\circ s$, and $P^{(k)}=I$.
	Let $S_i=\sum_{j<i}w^j$.
	By projection on the component of $v$ with $\bullet$ in position $i$, we get
	\[
		\forall i\geq 3,\qquad 0=\sum_{j<i}w^j-P^{(i)}(w^i)=(I+P^{(i)})(S_i)-P^{(i)}(S_{i+1})
	\]
	Since $I+P^{(i)}$ is invertible, a quick induction gives us $S_i=0$ for $i\geq 3$.
	Thus $w^1=-w^2$.
	Since $s(w^1)=-w^2$, we get $w^1=s(w^1)$, thus $w^1\in B_2^Y$.
	By Lemma~\ref{lem:key2}, $v_\bullet=0$, and $v=0$.

	Since we know that $\pi_R\circ J_R=I-Q$, that $J_R$ is injective, and that $\Ima J_R \cap \ker \pi_R =0$, we have shown the injectivity of $I-Q$.
\end{proof}

\section{Non-freeness of Zinbiel over Tortkara}

For two associative algebras $P$ and $Q$, a morphism $P\to Q$ endows $Q$ with a structure of left module, and a structure of right module over $P$.
Moreover, for $Q$ to be either left or right free over $P$, the above morphism needs to be injective.
The same phenomenon holds for operads; thus, one might wonder whether $\Zinb$ is left or right free over $\Tort$.
The answer is negative, and follows from rather straightforward computations.
Let us compute the minimal left and right generators of $\Zinb$ over $\Tort$, and check that the dimensions rule out any possibility of freeness.
To do so we use the language of the theory of species in this section.
In the remark following each proposition, we list some consequences of the results at the level of algebras.

\begin{proposition}
	The minimal generating species of $\Zinb$ as a right $\Tort$-module is $\Com$, the suboperad of $\Zinb$ generated by $\shuffle$.
	In particular, $\Zinb$ is not free as a right $\Tort$-module.
\end{proposition}

\begin{proof}
	Let $\mathcal{G}$ be a generating species of $\Zinb$ as a right $\Tort$-module.
	We have a surjective morphism $\mathcal{G}\circ\Tort\to\Zinb$.
	When evaluating at a point, $\Tort$ gives a point since the area bracket is skew-symmetric, and $\Zinb$ gives the free commutative associative algebra on one generator.
	Thus $\mathcal{G}$ contains $\Com$.

	It is proven in \cite{DLPR20} that $\Tort$ generates $\Zinb$ as a left $\Com$-module, thus $\Com$ generates $\Zinb$ as a right $\Tort$-module.

	To check that $\Zinb$ is not free, a simple comparison of the generating functions is enough:
	\begin{itemize}
		\item the exponential generating function of $\Zinb$ is $\frac{t}{1-t}$;
		\item the exponential generating function of $\Tort$ is $t+\frac{t^2}{2(1-t)}$;
		\item the exponential generating function of $\Com$ is $\exp(t)-1$;
		\item the exponential generating function of the free right $\Tort$-module generated by $\Com$ is: 
			\[
				\left(\exp(t)-1\right)\circ\left(t+\frac{t^2}{2(1-t)}\right)\neq\frac{t}{1-t}
			\]
	\end{itemize}
\end{proof}

\begin{remark}\label{rmk:UZ}
	Let us state some consequences of the above proposition at the level of algebras.
	Let $(\mathfrak{g},[,])$ be a Tortkara algebra. 
	The Zinbiel enveloping algebra of $\mathfrak{g}$ is the Zinbiel algebra $U_{\Zinb}(\mathfrak{g})=T(\mathfrak{g})/\langle [x,y] - (x\hs y - y\hs x)\rangle$.
	\begin{itemize}
		\item We have a surjective morphism $\pi_\mathfrak{g}:S(\mathfrak{g})\to U_{\Zinb}(\mathfrak{g})$.
		\item For some $\mathfrak{g}$, the map $\pi_\mathfrak{g}$ is not injective. In particular, $\mathfrak{g}$ does not a priori embed in $U_{\Zinb}(\mathfrak{g})$, which is confirmed by the existence of non-special Tortkara algebras.
		\item Any construction $F(\mathfrak{g})\twoheadrightarrow U_{\Zinb}(\mathfrak{g})$ functorial in $\mathfrak{g}$ as a vector space factors through $S(\mathfrak{g})$.
	\end{itemize}
\end{remark}

\begin{lemma}\label{lem:pol}
	The defining identity of Zinbiel algebras $(a\hs b)\hs c=a\hs (b\hs c)+a\hs (c\hs b)$ is equivalent to its \emph{polarised} version
	\begin{align*}
		(a\shuffle b)\shuffle c & = \{a\shuffle b,c\} + \{b\shuffle c,a\} + \{c\shuffle a,b\}\\
		\{a,b\}\shuffle c & = \{a,b\shuffle c\} + \{a\shuffle c,b\} - \{\{a,b\},c\}
	\end{align*}
	with $a\shuffle b=a\hs b + b\hs a$, and $\{a,b\}=a\hs b-b\hs a$.
\end{lemma}

\begin{proof}
	The proof is a direct computation.
	We write $(a\hs b)\hs c=a\hs (b\hs c)+a\hs (c\hs b)$ using $a\hs b=\frac{1}{2}(a\shuffle b + \{a,b\})$, and multiply by $4$
	\[
		(a\shuffle b)\shuffle c +\{a,b\}\shuffle c + \{a\shuffle b,c\} + \{\{a,b\},c\} = 2 a\shuffle(b\shuffle c) + 2\{a,b\shuffle c\}
	\]
	Let us exchange $a$ and $b$, subtract the result, and divide by $2$
	\[
		\{a,b\}\shuffle c + \{\{a,b\},c\} = (a\shuffle(b\shuffle c) - b\shuffle(a\shuffle c)) + \{a,b\shuffle c\} - \{b,a\shuffle c\}
	\]
	Since the shuffle product is associative, we get the second identity.
	Using associativity of the shuffle product, and subtracting the above identity, we get
	\[
		(a\shuffle b)\shuffle c = \{a\shuffle b,c\} + \{b\shuffle c,a\} + \{c\shuffle a,b\}
	\]
	Notice that these identities span a space of dimension $6$ under the action of $\mathfrak{S}_3$, which is the same dimension as for $(a\hs b)\hs c=a\hs (b\hs c)+a\hs (c\hs b)$, showing equivalence of these systems of identities.
\end{proof}

\begin{proposition}
	The minimal generating species of $\Zinb$ as a left $\Tort$-module is the species $\{\id,\shuffle\}$.
	In particular, $\Zinb$ is not free as a left $\Tort$-module.
\end{proposition}

\begin{proof}
	Let us denote by $\mathrm{area}\in \Zinb$ the area bracket.
	The species $\{\id,\shuffle\}$ is clearly minimal since $\shuffle\notin\Tort$, and $\shuffle+\lambda\mathrm{area}$ spans the regular representation of $\mathfrak{S}_2$.
	Let us show that it generates $\Zinb$.
	Any formal linear combination of compositions of Zinbiel products can be written with shuffle products and area brackets.
	Using the relations of Lemma~\ref{lem:pol}, we can rewrite each term of the linear combination to get shuffle products only in the leaves.

	To check that $\Zinb$ is not free, a simple comparison of the generating functions is enough:
	\begin{itemize}
		\item the exponential generating function of $\Zinb$ is $\frac{t}{1-t}$;
		\item the exponential generating function of $\Tort$ is $t+\frac{t^2}{2(1-t)}$;
		\item the exponential generating function of $\{\id,\shuffle\}$ is $t+\frac{t^2}{2}$;
		\item the exponential generating function of the free left $\Tort$-module generated by $\{\id,\shuffle\}$ is: 
			\[
				\left(t+\frac{t^2}{2(1-t)}\right)\circ\left(t+\frac{t^2}{2}\right)\neq\frac{t}{1-t}
			\]
	\end{itemize}
\end{proof}

\begin{remark}
	Let us state some consequences of the above proposition at the level of algebras.
	\begin{itemize}
		\item For any $X$, the Tortkara algebra $T(X)$ is generated by $X\sqcup X\shuffle X$.
		\item Let $G=\bigoplus_{n=1}^\infty G_n$ with $G_n\subseteq\Span(X^n)$ be a generating set of $T(X)$ as a Tortkara algebra, and let $\mathcal{G}_n$ be the sub-representation of $\mathfrak{S}_n$ spanned by $G_n$. 
			Then, $X\subseteq \mathcal{G}_1$, and $X\shuffle X\subseteq\mathcal{G}_2$.
		\item For any $X$, the Tortkara algebra $T(X)$ is not free.
	\end{itemize}
\end{remark}

Both right and left $\Tort$-module structures of $\Zinb$ are closely related to the operad $\gr_\mathrm{area}\Zinb$, the graded operad associated with the filtration induced by the area bracket. 

\begin{conjecture}
	Let us denote by $\{a,b\}$ and $a\cdot b$ the anticommutative and commutative products generating $\gr_{\mathrm{area}}\Zinb$. 
	The defining identities of $\gr_{\mathrm{area}}\Zinb $ are:
	\begin{itemize}
		\item the Tortkara identity;
		\item $(a\cdot b)\cdot c=0$;
		\item $\{a,b\}\cdot c = \{a,b\cdot c\} + \{a\cdot c,b\}$; and
		\item the infinite family $\{\{\dots\{a_1\cdot a_2,a_3\},\dots,a_{n-1}\},a_n\}=\{\{\dots\{a_1\cdot a_2,a_3\},\dots,a_{n}\},a_{n-1}\}$.
	\end{itemize}
\end{conjecture}

The above conjecture has been checked up to arity $7$ by computer.
We believe that it can be proven using Gröbner bases by showing that the dimension of the component of weight $1$ is $\frac{n!}{2}$; however, it would be more interesting to really understand how the infinite family of relations arises.
Indeed, these are linked to the kernel of $\pi_\mathfrak{g}$ of Remark~\ref{rmk:UZ}, and to the questions of speciality of Tortkara algebras.

\subsection*{Funding}
{\small The author is funded by a postdoctoral fellowship of the ERC Starting Grant “Low Regularity Dynamics via Decorated Trees” (LoRDeT) of Yvain Bruned (grant agreement No. 101075208).}

\subsection*{Acknowledgements}
{\small The author would like to thank Jeremy Reizenstein for the discussion on the spectrum of the top-to-random shuffle, and Rosa Preiß for the discussions on the area bracket.
The author would also like to thank Vladimir Dotsenko for discussions and for numerical computations on the Tortkara operad.

On the non-mathematical side, the author would like to thank Dima Roas, who was playing his DJ set at the Kalt when the author got the idea of the strategy proving the main theorem.
Good music definitely helped the author to get this idea.}

\subsection*{Disclosure of AI use.}
{\small An AI assistant was used to spellcheck the manuscript. 
All mathematical content is the author’s own.}

\printbibliography

\textsc{Institut Élie Cartan de Lorraine, UMR 7502, Faculté des Sciences et Technologies, Boulevard des Aiguillettes, 54506 Vandœuvre-lès-Nancy, France}\\
\textit{Email address:} \texttt{paul.laubie@univ-lorraine.fr}\\
The author does not consent to the use of this article in any step of the creation of an article fully or mostly written by an AI.

\end{document}